\documentclass[11pt,reqno]{amsart}

\usepackage[utf8]{inputenc}
\usepackage[T1]{fontenc}
\usepackage{amsmath,amssymb,amsthm,mathtools}
\usepackage[margin=1in]{geometry}
\usepackage[colorlinks=true,linkcolor=blue,citecolor=blue,urlcolor=blue]{hyperref}

\newtheorem{theorem}{Theorem}[section]
\newtheorem{proposition}[theorem]{Proposition}
\newtheorem{corollary}[theorem]{Corollary}
\newtheorem{lemma}[theorem]{Lemma}

\theoremstyle{definition}
\newtheorem{definition}[theorem]{Definition}
\newtheorem{example}[theorem]{Example}

\newcommand{\N}{\mathbb{N}}
\newcommand{\R}{\mathbb{R}}
\newcommand{\Sch}{\mathcal{S}(\mathbb{R})}
\newcommand{\id}{\mathrm{id}_{\mathbb{R}}}
\DeclareMathOperator{\supp}{supp}

\numberwithin{equation}{section}

\title[Expansivity and shadowing on $\mathcal{S}(\mathbb{R})$]{Positive topological expansivity and shadowing for composition operators on $\mathcal{S}(\mathbb{R})$}

\author{H\'ector Ariza}
\email{harirem@upvnet.upv.es}


\begin{document}

\begin{abstract}
We establish a complete characterization of positive topological expansivity for continuous composition operators $C_\psi f = f \circ \psi$ acting on the Schwartz space $\Sch$. Specifically, $C_\psi$ fails to be positively topologically expansive if and only if there exists a nonempty open interval $W \subset \R$ such that the set $B(W) := \bigcup_{n=0}^{\infty} \psi_n^{-1}(W)$ is bounded and the derivatives $\psi_n^{(j)}$ ($j \in \N$) are bounded on $\psi_n^{-1}(W)$ by constants $K_j$ independent of $n$. As a consequence, we recover and unify recent results on non-surjective, affine, and globally expanding symbols, and we show that positive topological expansivity also holds for  polynomials of odd degree exhibiting parabolic fixed points, critical points, or attracting fixed points.

We also investigate generalized hyperbolicity and the positive shadowing property for $C_\psi$ on $\Sch$. We prove that generalized hyperbolicity reduces to hyperbolicity with trivial splitting ($N=\{0\}$) and therefore implies the positive shadowing property for composition operators on $\Sch$. On the other hand, we show that $C_\psi$ fails to have the positive shadowing property whenever $\psi$ has a fixed point, is surjective, or has an orbit that fails to escape at a polynomial rate. In particular, positive topological expansivity and positive shadowing are mutually exclusive for composition operators on $\Sch$. Conversely, uniform summability of iterates yields the positive shadowing property. This leads to a complete dichotomy for non-constant polynomial symbols: $C_\psi$ is generalized hyperbolic (equivalently, has the positive shadowing property) if and only if $\psi$ has even degree and no fixed points. Finally, we provide a symbol whose composition operator has the positive shadowing property without being generalized hyperbolic.
\end{abstract}

\maketitle

\section{Introduction}

The study of composition operators $C_\psi f := f \circ \psi$ on the Schwartz space $\Sch$ was initiated by Galbis and Jord\`a~\cite{GJ}. They proved that a function $\psi \in C^\infty(\R)$ is a \emph{symbol} for $\Sch$ (i.e. $C_\psi$ maps $\Sch$ into itself) if and only if:
\begin{enumerate}
    \item[(i)] for every $j \in \N$ there exist constants $C, p > 0$ such that
    \[
        |\psi^{(j)}(x)| \le C(1 + |\psi(x)|^2)^p \qquad (x \in \R);
    \]
    \item[(ii)] there exists $k > 0$ such that $|\psi(x)| \ge |x|^{1/k}$ for all $|x| \ge k$.
\end{enumerate}
In particular, every symbol $\psi$ is a proper map ($\lim_{|x|\to\infty} |\psi(x)| = \infty$), so its image $\psi(\R)$ is a closed unbounded interval, and every non-constant polynomial is a symbol for $\Sch$. Moreover, Galbis and Jord\`a showed that $C_\psi$ is never compact on $\Sch$~\cite{GJ}. \\

The linear dynamics of composition operators on $\Sch$ was subsequently investigated by Fern\'andez, Galbis, and Jord\`a~\cite{FGJ}, who proved that $C_\psi$ is never supercyclic and characterized power-boundedness and mean ergodicity for monotonic and polynomial symbols. Recall that a continuous linear operator $T$ on a locally convex space is \emph{power-bounded} if the family $\{T^n : n \ge 0\}$ is equicontinuous. For a polynomial $\psi$ of degree greater than one, $C_\psi$ is power-bounded on $\Sch$ if and only if $\psi$ is of even degree and lacks fixed points~\cite{FGJ}. \\

In the Banach space setting, Bernardes, Cirilo, Darji, Messaoudi, and Pujals~\cite{BCDMP} characterized (positive) expansivity of linear operators in terms of the unboundedness of the orbits of all nonzero vectors and clarified its interplay with shadowing, hypercyclicity, and Li--Yorke chaos. Recently, Bernardes, Caraballo, Darji, F\'avaro, and Peris~\cite{BCDFP} extended these concepts to arbitrary locally convex spaces, introducing topological expansivity and studying its relationships with generalized hyperbolicity and the shadowing property. This broader locally convex framework has become an active area of research (see, for instance,~\cite{LM}).\\

Within this locally convex framework, Henríquez-Amador and Rojas~\cite{HR} examined generalized hyperbolicity, positive shadowing, and positive topological expansivity for composition operators on $\Sch$. Among other results, they showed that composition operators induced by surjective symbols on $\Sch$ are never generalized hyperbolic and that polynomial symbols of even degree never generate topologically expansive operators; they also obtained a characterization for affine symbols and claimed that no polynomial symbol generates an operator with the positive shadowing property~\cite{HR}. \\

In this note, we provide a complete characterization of positive topological expansivity for arbitrary symbols $\psi \in C^\infty(\R)$ on $\Sch$ (Theorem~\ref{thm:main}). Whereas power-boundedness requires global polynomial estimates on $\psi_n^{(j)}$ over all of $\R$~\cite{FGJ}, the failure of positive topological expansivity---that is, the existence of a single bounded nonzero orbit---is equivalent to the existence of a nonempty open interval $W \subset \R$ such that $B(W)=\bigcup_{n=0}^{\infty} \psi_n^{-1}(W)$ is bounded and that for each $j\in\N$, $|\psi_n^{(j)}|$ is bounded on $\psi_n^{-1}(W)$ by a constant $K_j$ independent of $n$. In Section~\ref{sec:examples}, we show how this criterion gives the full classification for affine symbols, recovers the non-expansivity of non-surjective symbols and the global expansion criterion $|\psi'| > 1$, and shows that positive topological expansivity also holds well beyond this condition, including symbols with parabolic fixed points ($\psi(x) = x + x^3$), non-monotonic polynomials with critical points ($\psi(x) = 4x^3 - 3x$), and symbols with attracting fixed points ($\psi(x) = \frac{1}{2}x + x^3$). \\

In Section~\ref{sec:shadowing}, we study generalized hyperbolicity and the positive shadowing property for $C_\psi$ on $\Sch$. We show that any generalized hyperbolic splitting $\Sch = M \oplus N$ for $C_\psi$ necessarily satisfies $N = \{0\}$, which means that generalized hyperbolicity coincides with hyperbolicity with trivial splitting, giving short proofs of the lack of generalized hyperbolicity for surjective symbols and for symbols with fixed points (Proposition~\ref{prop:gh}). For positive shadowing, we give a direct proof that $C_\psi$ lacks the positive shadowing property whenever $\psi$ has a fixed point (Proposition~\ref{prop:fixed}), and extend this obstruction to all surjective symbols (Proposition~\ref{prop:surjective}). As a consequence, positive topological expansivity and the positive shadowing property are mutually exclusive for composition operators on $\Sch$ (Corollary~\ref{cor:mutex}). We then prove that positive shadowing forces every orbit of $\psi$ to escape at least polynomially (Theorem~\ref{prop:escape}).\\

Conversely, uniform summability of iterates implies positive shadowing (Proposition~\ref{prop:summable}); in particular, unlike in general Fr\'echet spaces~\cite{BCDFP}, generalized hyperbolicity implies positive shadowing for $C_\psi$ on $\Sch$ (Corollary~\ref{cor:gh-implies-shad}). Using this criterion, we give an elementary proof that $\psi(x) = x^2 + 1$ induces a generalized hyperbolic operator with positive shadowing (Example~\ref{ex:x2plus1}) and extend it to a complete polynomial dichotomy: a non-constant polynomial induces a generalized hyperbolic (equivalently, positively shadowing) operator on $\Sch$ if and only if it has even degree and no fixed points (Theorem~\ref{prop:poly-dichotomy}), refuting the claim in~\cite{HR}. We also provide a symbol whose composition operator has the positive shadowing property without being generalized hyperbolic (Example~\ref{ex:no-gh}). We conclude in Section~\ref{sec:open} with two open questions.

\section{Preliminaries and notation}\label{sec:prelim}

Throughout this note, we write $\N := \{1, 2, \dots\}$ and $\N_0 := \N \cup \{0\}$. We endow the Schwartz space $\Sch$ with the increasing family of norms 
\begin{equation}\label{defNormm}
    \|f\|_m := \max_{0 \le j \le m} \sup_{x \in \R} (1 + |x|)^m \hspace{0.04cm}|f^{(j)}(x)|, \qquad m \in \N_0,
\end{equation}
which induces the standard Fr\'echet space topology of $\Sch$.\\

Given a symbol $\psi \in C^\infty(\R)$ for $\Sch$, the associated continuous linear composition operator $C_\psi \colon \Sch \to \Sch$ is defined by $C_\psi f := f \circ \psi$. We denote the iterates of $\psi$ by $\psi_0 := \id$ and $\psi_n := \psi \circ \psi_{n-1}$ for $n \in \N$, so that $C_\psi^n f = f \circ \psi_n$. For any subset $W \subset \R$ and $n \in \N_0$, we write
\[
    \psi_n^{-1}(W) := \{x \in \R : \psi_n(x) \in W\}
\]
for the preimage of $W$ under $\psi_n$, and we define the corresponding set $B(W)$ as
\[
    B(W) := \bigcup_{n=0}^{\infty} \psi_n^{-1}(W).
\]

Following~\cite{BCDFP,HR}, we recall the locally convex formulations of positive topological expansivity, positive shadowing, and generalized hyperbolicity.

\begin{definition}\label{def:pte}
A continuous linear operator $T \colon \Sch \to \Sch$ is called \emph{positively topologically expansive} (PTE) if for every $f \in \Sch \setminus \{0\}$ there exists $m \in \N_0$ such that
\[
    \sup_{n \ge 0} \|T^n f\|_m = \infty.
\]
\end{definition}
 Note that the index $m$ in Definition~\ref{def:pte} is allowed to depend on $f$.

\begin{definition}\label{def:shadowing}
Let $T \colon \Sch \to \Sch$ be a continuous linear operator. Given a neighborhood $U$ of $0$ in $\Sch$, a sequence $(f_n)_{n \ge 0}$ in $\Sch$ is called a \emph{$U$-pseudotrajectory} of $T$ if
\[
    f_{n+1} - T f_n \in U \qquad \text{for all } n \ge 0.
\]
We say that $T$ has the \emph{positive shadowing property} if for every neighborhood $V$ of $0$ in $\Sch$ there exists a neighborhood $U$ of $0$ in $\Sch$ such that every $U$-pseudotrajectory $(f_n)_{n \ge 0}$ is \emph{$V$-shadowed} by the orbit of some $h \in \Sch$, that is,
\[
    f_n - T^n h \in V \qquad \text{for all } n \ge 0.
\]
\end{definition}

\begin{definition}\label{def:gh}
A continuous linear operator $T \colon \Sch \to \Sch$ is called \emph{generalized hyperbolic} if there exists a topological direct sum decomposition $\Sch = M \oplus N$, with $M$ and $N$ being closed subspaces, such that:
\begin{enumerate}
    \item[(GH1)] $T(M) \subseteq M$;
    \item[(GH2)] $T(N) \supseteq N$ and the restriction $T|_N \colon N \to T(N)$ is a topological isomorphism;
    \item[(GH3)] for every $m \in \N_0$ there exist $r \in \N_0$, $c > 0$, and $t \in ]0, 1[$ such that
    \[
        \|T^n y\|_m \le c\hspace{0.05cm} t^n\hspace{0.05cm} \|y\|_r \quad (\forall y \in M,\; \forall n \in \N_0)
        \qquad\text{and}\qquad
        \|S^n z\|_m \le c\hspace{0.05cm} t^n \hspace{0.05cm}\|z\|_r \quad (\forall z \in N,\; \forall n \in \N_0),
    \]
    where $S := (T|_N)^{-1} \colon T(N) \to N$ is restricted to $N$.
\end{enumerate}
If, in addition, both $M$ and $N$ are $T$-invariant, then $T$ is called \emph{hyperbolic}; if moreover $M = \{0\}$ or $N = \{0\}$, we say that $T$ is \emph{hyperbolic with trivial splitting}.
\end{definition}

As shown in~\cite{BCDFP}, generalized hyperbolicity and hyperbolicity are independent of the choice of the directed family of seminorms inducing the topology of $\Sch$. 

\section{Main characterization}\label{sec:main}

We adopt the standard convention that $0^0 = 1$ in Fa\`a di Bruno's formula.

\begin{theorem}\label{thm:main}
Let $\psi \in C^\infty(\R)$ be a symbol for $\Sch$. Then $C_\psi$ is not positively topologically expansive on $\Sch$ if and only if there exists a nonempty open interval $W \subset \R$ such that:
\begin{enumerate}
    \item[(i)] $B(W)$ is bounded in $\R$; and
    \item[(ii)] for every $j \in \N$,
    \[
        \sup_{n \ge 1} \sup_{x \in \psi_n^{-1}(W)} |\psi_n^{(j)}(x)| < \infty.
    \]
\end{enumerate}
\end{theorem}

\begin{proof}
$(\Rightarrow)$ Suppose that $C_\psi$ is not positively topologically expansive on $\Sch$. Then there exists $f \in \Sch \setminus \{0\}$ such that, for every $m \in \N_0$,
\[
    M_m := \sup_{n \ge 0} \|C_\psi^n f\|_m < \infty.
\]
Since $f \in \Sch$ is nonzero, $f$ cannot be constant and hence, there exists $y_0 \in \R$ such that $f'(y_0) \ne 0$. By continuity of $f'$, there exist an open interval $W_0$ containing $y_0$ and a constant $\delta_1 > 0$ such that $|f'(y)| \ge \delta_1$ for all $y \in W_0$. Since $f$ is strictly monotonic on $W_0$, it vanishes at most once in $W_0$, so there exists $y_1 \in W_0$ with $f(y_1) \ne 0$. By continuity of $f$ at $y_1$, there is a nonempty open interval $W \subseteq W_0$ (containing $y_1$) and a constant $\delta_0 > 0$ such that
\begin{equation}\label{eq:lower-bounds}
    |f(y)| \ge \delta_0 \quad\text{and}\quad |f'(y)| \ge \delta_1 \qquad \text{for all } y \in W.
\end{equation}

\emph{Proof of~(i).} Let $n \in \N_0$ and $x \in \psi_n^{-1}(W)$. Obviously, $\psi_n(x) \in W$. Using the definition of $\|\bullet\|_1$ with $j=0$ in \eqref{defNormm} and \eqref{eq:lower-bounds}, we obtain
\[
    \delta_0 \hspace{0.03cm}(1 + |x|) \le (1 + |x|)\hspace{0.03cm} |f(\psi_n(x))| \le \|C_\psi^n f\|_1 \le M_1.
\]
Thus $|x| \le M_1 / \delta_0$ for all $x \in B(W)$, which proves that $B(W)$ is bounded in $\R$.\\

\emph{Proof of~(ii).} We prove by induction on $j \in \N$ that there exist constants $K_j >0$ such that $|\psi_n^{(j)}(x)| \le K_j$ for all $n \ge 1$ and all $x \in \psi_n^{-1}(W)$.\\

For the case $j = 1$, we have the following chain of inequalities:
\[
    \delta_1 \hspace{0.05cm} |\psi_n'(x)| \le |f'(\psi_n(x))  \hspace{0.05cm}\psi_n'(x)| = |(C_\psi^n f)'(x)| \le (1 + |x|) \hspace{0.05cm} |(C_\psi^n f)'(x)| \le \|C_\psi^n f\|_1 \le M_1,
\] for every $n \ge 1$ and $x \in \psi_n^{-1}(W)$, so the claim follows with $K_1 := \frac{M_1}{\delta_1}> 0$.\\

We now fix $j \ge 2$ and assume that for each $1 \le l \le j - 1$ there exists $K_l >0$ such that $|\psi_n^{(l)}(x)| \le K_l$ for all $n \ge 1$ and all $x \in \psi_n^{-1}(W)$. Applying Fa\`a di Bruno's formula to $(C_\psi^n f)^{(j)}(x)$ and separating the term corresponding to $k_j = 1$ and $k_1 = \dots = k_{j-1} = 0$, we obtain:
\begin{equation}\label{FaaDiBruno1}
    (C_\psi^n f)^{(j)}(x) = f'(\psi_n(x)) \psi_n^{(j)}(x) + S_{j,n}(x),
\end{equation}
where
\[
    S_{j,n}(x) := \sum_{k=2}^{j} f^{(k)}(\psi_n(x))
    \sum_{\substack{k_1,\dots,k_j \in \N_0 \\ k_1+\dots+k_j = k \\ k_1+2k_2+\dots+jk_j = j}}
    \frac{j!}{k_1!\cdots k_j!} \prod_{\ell=1}^{j} \left(\frac{\psi_n^{(\ell)}(x)}{\ell!}\right)^{k_\ell}.
\]
Let $(k_1,...,k_j)\in\mathbb{N}^j_0$ so that $k_1+2k_2+\dots+jk_j = j$ and $k=k_1+k_2+...+k_j\geq 2$. Subtracting $\sum_{\ell=1}^{j} k_\ell = k$ from $\sum_{\ell=1}^{j} \ell k_\ell = j$ gives $\sum_{\ell=1}^{j} (\ell-1)k_\ell = j - k$. Since every term is non-negative, we have that $(\ell-1)k_\ell \le j - k$, for every $\ell\in\{1,2,...,j\}$. Therefore, whenever $k_\ell \ge 1$ we have $\ell \le j - k + 1 \le j - 1$, so that $k_\ell = 0$ for all $\ell > j - k + 1$. Consequently, only derivatives of $\psi_n$ of order $1 \le \ell \le j - 1$ appear in $S_{j,n}(x)$. By the induction hypothesis, it holds:
\[
    \prod_{\ell=1}^{j} \left|\frac{\psi_n^{(\ell)}(x)}{\ell!}\right|^{k_\ell}
    = \prod_{\ell=1}^{j-k+1} \left|\frac{\psi_n^{(\ell)}(x)}{\ell!}\right|^{k_\ell}
    \le \prod_{\ell=1}^{j-k+1} \left(\frac{K_\ell}{\ell!}\right)^{k_\ell},
\]  for all $n \ge 1$ and $x \in \psi_n^{-1}(W)$. Since $|f^{(k)}(\psi_n(x))| \le \sup_{y \in \R} |f^{(k)}(y)| \le \|f\|_k$ for $2 \le k \le j$, we obtain
\[
    |S_{j,n}(x)| \le \sum_{k=2}^{j} \|f\|_k
    \sum_{\substack{k_1,\dots,k_j \in \N_0 \\ k_1+\dots+k_j = k \\ k_1+2k_2+\dots+jk_j = j}}
    \frac{j!}{k_1!\cdots k_j!} \prod_{\ell=1}^{j-k+1} \left(\frac{K_\ell}{\ell!}\right)^{k_\ell} =: R_j < \infty,
\]
where $R_j$ depends only on $j$, $f$, and $K_1, \dots, K_{j-1}$. Using again \eqref{eq:lower-bounds} and the triangle inequality applied to \eqref{FaaDiBruno1} together with $|(C_\psi^n f)^{(j)}(x)| \le \|C_\psi^n f\|_j \le M_j$, we conclude that
\[
    \delta_1 |\psi_n^{(j)}(x)| \le |(C_\psi^n f)^{(j)}(x)| + |S_{j,n}(x)| \le M_j + R_j
\]
for all $n \ge 1$ and all $x \in \psi_n^{-1}(W)$. Setting $K_j := \frac{M_j + R_j}{\delta_1} >0$ completes the induction and establishes~(ii).

\medskip
$(\Leftarrow)$ Conversely, assume that there exists a nonempty open interval $W \subset \R$ satisfying~(i) and~(ii). Fix $f \in \Sch \setminus \{0\}$ with compact support contained in $W$. \\ 

On the one hand, for every $n \ge 1$ and $x \notin \psi_n^{-1}(W)$, we have $\psi_n(x) \notin W$ and since $\supp(f) \subset W$ is compact and $\psi_n$ is continuous, the open set $\psi_n^{-1}(\R \setminus \supp(f))$ is a neighborhood of $x$ on which $f \circ \psi_n \equiv 0$; hence $(C_\psi^n f)^{(j)}(x) = 0$ for all $j \in \N_0$. It follows that $\|C_\psi^n f\|_m = 0$ whenever $\psi_n^{-1}(W) = \emptyset$, and otherwise the supremum in the definition of $\|C_\psi^n f\|_m$ coincides with the supremum over $\psi_n^{-1}(W)$. \\

On the other hand, by~(i), there exists $R > 0$ such that $|x| \le R$ for all $x \in B(W)$. Fix $m \in \N_0$. For $j = 0$, we have $|(f \circ \psi_n)(x)| \le \|f\|_0 =: D_0$ for all $n \ge 1$ and $x \in \psi_n^{-1}(W)$. If $m \ge 1$, condition~(ii) implies that there are constants $K_\ell>0$ ($1 \le \ell \le m$) such that $|\psi_n^{(\ell)}(x)| \le K_\ell$ for all $n \ge 1$ and $x \in \psi_n^{-1}(W)$. For each $1 \le j \le m$, by Fa\`a di Bruno's formula we have:
\begin{align*}
    |(f \circ \psi_n)^{(j)}(x)|
    &= \left| \sum_{k=1}^{j} f^{(k)}(\psi_n(x))
    \sum_{\substack{k_1,\dots,k_j \in \N_0 \\ k_1+\dots+k_j = k \\ k_1+2k_2+\dots+jk_j = j}}
    \frac{j!}{k_1!\cdots k_j!} \hspace{0.05cm}\prod_{\ell=1}^{j} \left(\frac{\psi_n^{(\ell)}(x)}{\ell!}\right)^{k_\ell} \right| \\
    &\le \sum_{k=1}^{j} \|f\|_k
    \sum_{\substack{k_1,\dots,k_j \in \N_0 \\ k_1+\dots+k_j = k \\ k_1+2k_2+\dots+jk_j = j}}
    \frac{j!}{k_1!\cdots k_j!} \hspace{0.05cm}\prod_{\ell=1}^{j} \left(\frac{K_\ell}{\ell!}\right)^{k_\ell} =: D_j < \infty, 
\end{align*} for all $n \ge 1$ and $x \in \psi_n^{-1}(W)$. Let $C_m := \max\{D_j: 0 \le j \le m\}>0$. Using $|x| \le R$ for all $x \in \psi_n^{-1}(W) \subseteq B(W)$, we obtain for every $n \ge 1$:
\[
    \|C_\psi^n f\|_m = \max_{0 \le j \le m} \sup_{x \in \psi_n^{-1}(W)} (1 + |x|)^m\hspace{0.05cm} |(f \circ \psi_n)^{(j)}(x)| \le (1 + R)^m \hspace{0.05cm}C_m.
\]
Therefore, $\sup_{n \ge 0} \|C_\psi^n f\|_m < \infty$ for every $m \in \N_0$, which implies that $C_\psi$ is not positively topologically expansive on $\Sch$.
\end{proof}

\section{Corollaries and examples}\label{sec:examples}

Theorem~\ref{thm:main} unifies and strengthens several results from~\cite{HR} while simplifying their proofs.

\begin{corollary}\label{cor:nonsurj}
If a symbol $\psi$ for $\Sch$ is not surjective (in particular, if $\psi$ is a polynomial of even degree $d\geq 2$), then $C_\psi$ is not positively topologically expansive on $\Sch$.
\end{corollary}

\begin{proof}
Since $\psi$ is a symbol, it is proper~\cite{GJ}, so $\psi(\R)$ is closed in $\R$. Because $\psi$ is not surjective, $\R \setminus \psi(\R)$ is a nonempty open set and therefore contains a bounded nonempty open interval $W$. As $\psi_n(\R) \subseteq \psi(\R)$, we have $\psi_n^{-1}(W) = \emptyset$ for all $n \ge 1$, so $B(W) = W$ is bounded and condition~(ii) of Theorem~\ref{thm:main} holds trivially; hence $C_\psi$ is not positively topologically expansive on $\Sch$ by Theorem~\ref{thm:main}.
\end{proof}

\begin{corollary}\label{cor:affine}
Let $\psi(x) = ax + b$ with $a\not=0$ and $b \in \R$. Then $C_\psi$ is positively topologically expansive on $\Sch$ if and only if either $|a| \ne 1$, or $a = 1$ and $b \ne 0$.
\end{corollary}

\begin{proof}
If $a = 1$ and $b = 0$, or if $a = -1$ and $b \in \R$, then $\psi_2 = \id$, so for any bounded open interval $W$, the corresponding $B(W) = W \cup \psi^{-1}(W)$ is bounded. Clearly, $|\psi_n'(x)|= 1$ and $\psi_n''(x)=0$ for all $x\in\R$; hence $C_\psi$ is not PTE by Theorem~\ref{thm:main}.\vspace{0.07cm}

Conversely, we have the following cases:
\begin{itemize}
    \item If $a = 1$ and $b \ne 0$, then $\psi_n^{-1}(W) = W - nb$, so $B(W)$ is unbounded for every nonempty open interval $W$, and~(i) fails.
    \item If $0 < |a| < 1$, let $x_* := b / (1 - a)$ be the unique fixed point of $\psi$. Then $\psi(x) - x_* = a\hspace{0.03cm}(x - x_*)$ for all $x \in \R$, and by induction $\psi_n(x) - x_* = a^n\hspace{0.03cm}(x - x_*)$ for all $n \ge 1$. For any nonempty open interval $W \subset \R$, choose $y \in W \setminus \{x_*\}$. Since $a \ne 0$, the function $\psi_n$ is bijective and the points $\psi_n^{-1}(y) \in \psi_n^{-1}(W) \subseteq B(W)$ satisfy
    \[
        |\psi_n^{-1}(y) - x_*| = |a|^{-n}\hspace{0.06cm}|y - x_*| \xrightarrow[n\to\infty]{} \infty,
    \]
    because $|a|^{-1} > 1$ and $|y - x_*| > 0$. Hence $B(W)$ is unbounded and~(i) fails.
    \item If $|a| > 1$, then $\psi$ is surjective and $|\psi_n'(x)| = |a|^n \to \infty$ for all $x \in \psi_n^{-1}(W)$, so~(ii) fails for $j = 1$.
\end{itemize}
By Theorem~\ref{thm:main}, $C_\psi$ is PTE in all of them.
\end{proof}

\begin{corollary}\label{cor:global}
Let $\psi \in C^\infty(\R)$ be a symbol for $\Sch$ satisfying $|\psi'(x)| > 1$ for all $x \in \R$. Then $C_\psi$ is positively topologically expansive on $\Sch$.
\end{corollary}

\begin{proof}
Since $|\psi'(x)| > 1$ for all $x\in \R$, $\psi$ is a bijection of $\R$. Let $W \subset \R$ be any nonempty open interval such that $B(W)$ is bounded. Then $\overline{B(W)}$ is compact, so $\lambda := \min_{x \in \overline{B(W)}} |\psi'(x)| > 1$. For each $n \ge 1$ and $x \in \psi_n^{-1}(W)$ (which is nonempty by surjectivity), all points $\psi_k(x)$ ($0 \le k \le n - 1$) satisfy $\psi_{n-k}(\psi_k(x)) = \psi_n(x) \in W$ and hence belong to $B(W)$. By the chain rule,
\[
    |\psi_n'(x)| = \prod_{k=0}^{n-1} |\psi'(\psi_k(x))| \ge \lambda^n \xrightarrow[n\to\infty]{} \infty.
\]
Thus condition~(ii) of Theorem~\ref{thm:main} fails for $j = 1$, and $C_\psi$ is PTE.
\end{proof}

Theorem~\ref{thm:main} also shows that the condition $|\psi'| > 1$ is far from necessary for positive topological expansivity, even among cubic polynomials.

\begin{example}\label{ex:parabolic}
Consider $\psi(x) = x + x^3$. Then $\psi$ is a strictly increasing odd diffeomorphism of $\R$. Let $W \subset \R$ be any nonempty open interval. Since each $\psi_n$ is odd, $\psi_n'$ is even and $\psi_n^{-1}(-W) = -\psi_n^{-1}(W)$, so $\sup_{x \in \psi_n^{-1}(W)} |\psi_n'(x)| = \sup_{x \in \psi_n^{-1}(-W)} |\psi_n'(x)|$; replacing $W$ by $-W$ if necessary, we may assume that $W$ contains a point $y > 0$. Set $x_0 := y$ and $x_n := \psi_n^{-1}(y) \in \psi_n^{-1}(W)$ for $n \ge 1$. Then $x_m > 0$ and $\psi(x_m) = x_{m-1}$ for all $m \ge 1$, so $\psi_j(x_n) = x_{n-j}$ for $0 \le j \le n - 1$ and
\[
    x_{m-1} = x_m + x_m^3 = x_m(1 + x_m^2) > x_m \qquad \text{for all } m \ge 1.
\]
Hence $(x_m)_{m \ge 0}$ is a positive strictly decreasing sequence, so $L := \lim_{m \to \infty} x_m \ge 0$ exists. Passing to the limit in $x_{m-1} = x_m + x_m^3$ yields $L = L + L^3$, and thus $L = 0$. By the chain rule,
\[
    \psi_n'(x_n)
    = \prod_{j=0}^{n-1} \psi'(\psi_j(x_n))
    = \prod_{m=1}^{n} (1 + 3x_m^2)
    > \prod_{m=1}^{n} (1 + x_m^2)
    = \prod_{m=1}^{n} \frac{x_{m-1}}{x_m}
    = \frac{y}{x_n}
    \xrightarrow[n\to\infty]{} \infty.
\]
Thus condition~(ii) of Theorem~\ref{thm:main} fails for $j = 1$ on every nonempty open interval $W$, and $C_\psi$ is PTE by Theorem~\ref{thm:main}.
\end{example}

\begin{example}\label{ex:chebyshev}
Consider the cubic Chebyshev polynomial $\psi(x) = 4x^3 - 3x$, which has critical points at $x = \pm 1/2$ and satisfies $\psi_n(\cos\theta) = \cos(3^n \theta)$ for all $\theta \in \R$ and $n \ge 1$.\footnote{By the triple-angle identity $\cos(3\theta) = 4\cos^3\theta - 3\cos\theta = \psi(\cos\theta)$, the relation $\psi_n(\cos\theta) = \cos(3^n\theta)$ follows immediately by induction on $n \ge 1$.} Let $W \subset \R$ be any nonempty open interval:
\begin{itemize}
    \item If $W \cap ]-1, 1[ \ne \emptyset$, pick $y = \cos\theta_0 \in W \cap ]-1, 1[$ with $\theta_0 \in ]0, \pi[$ and set $x_n := \cos(\theta_0 / 3^n)$ for $n \ge 1$. Then $\psi_n(x_n) = \cos(3^n \cdot \theta_0 / 3^n) = \cos\theta_0 = y \in W$, so $x_n \in \psi_n^{-1}(W)$. Differentiating $\psi_n(\cos\theta) = \cos(3^n\theta)$ with respect to $\theta$ gives
    \[
        -\psi_n'(\cos\theta)\sin\theta = -3^n \sin(3^n\theta),
    \]
    and hence $\psi_n'(\cos\theta)\sin\theta = 3^n \sin(3^n\theta)$ for all $\theta \in \R$. Evaluating at $\theta = \theta_0 / 3^n \in ]0, \pi/3[$ (where $\sin(\theta_0 / 3^n) > 0$) and using $\sin(\theta_0 / 3^n) < \theta_0 / 3^n$ together with $\sin\theta_0 > 0$, we obtain
    \[
        \psi_n'(x_n)
        = \frac{3^n \sin\theta_0}{\sin(\theta_0 / 3^n)}
        > \frac{3^n \sin\theta_0}{\theta_0 / 3^n}
        = \frac{\sin\theta_0}{\theta_0}\, 9^n
        \xrightarrow[n\to\infty]{} \infty.
    \]
     \item If $W \cap ]-1, 1[ = \emptyset$, we must have either $W \subseteq ]1, \infty[$ or $W \subseteq ]-\infty, -1[$; denote this half-line by $I$ and pick $y \in W \subseteq I$. Because $\psi'(x) = 12x^2 - 3 > 9 > 0$ for all $x \in I$, with $\psi(\pm 1) = \pm 1$ and $\lim_{x \to \pm\infty} \psi(x) = \pm\infty$, the restriction $\psi|_I \colon I \to I$ is a bijection. Define recursively $x_0 := y$ and $x_m := (\psi|_I)^{-1}(x_{m-1}) \in I$ for $m \ge 1$. Then $\psi(x_m) = x_{m-1}$ for all $m \ge 1$, so $\psi_n(x_n) = y \in W$ (hence $x_n \in \psi_n^{-1}(W)$) and $\psi_k(x_n) = x_{n-k} \in I$ for $0 \le k \le n - 1$. In particular, $|x_m| > 1$ and therefore $\psi'(x_m) = 12x_m^2 - 3 > 9$ for every $m \ge 1$. By the chain rule,
    \[
        \psi_n'(x_n)
        = \prod_{k=0}^{n-1} \psi'(\psi_k(x_n))
        = \prod_{m=1}^{n} \psi'(x_m)
        = \prod_{m=1}^{n} (12x_m^2 - 3)
        > \prod_{m=1}^{n} 9
        = 9^n
        \xrightarrow[n\to\infty]{} \infty.
    \]
\end{itemize}
In all cases, condition~(ii) of Theorem~\ref{thm:main} fails for $j = 1$, so $C_\psi$ is PTE by Theorem~\ref{thm:main}.
\end{example}

\begin{example}\label{ex:attracting}
Consider $\psi(x) = \frac{1}{2}x + x^3$, which is a strictly increasing odd diffeomorphism of $\R$ with an attracting fixed point at $0$ ($\psi'(0) = 1/2$) and two repelling fixed points at $\pm 1/\sqrt{2}$ ($\psi'(\pm 1/\sqrt{2}) = 2$). Notice that for any open interval $W \subset ]-1/\sqrt{2}, 1/\sqrt{2}[$ containing $0$, the corresponding $B(W)$ is contained in $]-1/\sqrt{2}, 1/\sqrt{2}[$ and hence is bounded, so condition~(i) of Theorem~\ref{thm:main} holds for such intervals. Nevertheless, $C_\psi$ is PTE. \\

Indeed, let $W \subset \R$ be any nonempty open interval. Since each $\psi_n$ is odd, $\psi_n'$ is even and $\psi_n^{-1}(-W) = -\psi_n^{-1}(W)$; replacing $W$ by $-W$ if necessary, we may assume that $W$ contains a point $y > 0$ with $y \ne 1/\sqrt{2}$. Set $x_0 := y$ and $x_n := \psi_n^{-1}(y) \in \psi_n^{-1}(W)$ for $n \ge 1$, so that $\psi(x_k) = x_{k-1}$ for all $k \ge 1$ and $\psi_j(x_n) = x_{n-j}$ for $0 \le j \le n - 1$.
\begin{itemize}
    \item If $0 < y < 1/\sqrt{2}$, then $\psi$ maps $]0, 1/\sqrt{2}[$ bijectively onto itself with $\psi(x) < x$ on $]0, 1/\sqrt{2}[$. Hence $(x_k)_{k \ge 1}$ is strictly increasing in $]0, 1/\sqrt{2}[$, and its limit $L \in ]y, 1/\sqrt{2}]$ satisfies $\psi(L) = L$, forcing $L = 1/\sqrt{2}$. As $\psi'(1/\sqrt{2}) = 2$ and $\psi'$ is continuous, there exists $n_0 \ge 1$ such that $\psi'(x_k) \ge 3/2$ for all $k \ge n_0$. Since $\psi'(x) = \frac{1}{2} + 3x^2 \ge 1/2$ for all $x\in\R$, the chain rule gives, for all $n \ge n_0$,
    \[
        \psi_n'(x_n)
        = \prod_{k=1}^{n} \psi'(x_k)
        = \left(\prod_{k=1}^{n_0 - 1} \psi'(x_k)\right)\left(\prod_{k=n_0}^{n} \psi'(x_k)\right)
        \ge 2^{-(n_0 - 1)} \left(\frac{3}{2}\right)^{n - n_0 + 1}
        \xrightarrow[n\to\infty]{} \infty.
    \]
    \item If $y > 1/\sqrt{2}$, then since $\psi$ is strictly increasing with $\psi(1/\sqrt{2}) = 1/\sqrt{2}$, we have $x_k > 1/\sqrt{2}$ for all $k \ge 1$. As $\psi'(x) = \frac{1}{2} + 3x^2 > 2$ on $]1/\sqrt{2}, \infty[$, the chain rule gives
    \[
        \psi_n'(x_n) = \prod_{k=1}^{n} \psi'(x_k) > 2^n \xrightarrow[n\to\infty]{} \infty.
    \]
\end{itemize}
Therefore condition~(ii) of Theorem~\ref{thm:main} fails for $j = 1$ on every nonempty open interval $W$, and $C_\psi$ is PTE by Theorem~\ref{thm:main}. Thus condition~(i) alone does not prevent positive topological expansivity.
\end{example}

\section{Generalized hyperbolicity and the positive shadowing property}\label{sec:shadowing}

\begin{proposition}\label{prop:gh}
Let $\psi \in C^\infty(\R)$ be a symbol for $\Sch$. The following statements are equivalent:
\begin{enumerate}
    \item[(a)] $C_\psi$ is generalized hyperbolic on $\Sch$;
    \item[(b)] $C_\psi$ is hyperbolic on $\Sch$ with trivial splitting ($M = \Sch$, $N = \{0\}$);
    \item[(c)] for every $m \in \N_0$ there exist $r \in \N_0$, $c > 0$, and $t \in ]0, 1[$ such that
    \begin{equation}\label{eq:exp-decay}
        \|C_\psi^n f\|_m \le c\, t^n\, \|f\|_r \qquad \text{for all } f \in \Sch \text{ and } n \in \N_0.
    \end{equation}
\end{enumerate}
In particular, if $\psi$ is surjective or has a fixed point, then $C_\psi$ is not generalized hyperbolic on $\Sch$.
\end{proposition}

\begin{proof}
$(\text{a}) \Rightarrow (\text{b})$: Assume that $C_\psi$ is generalized hyperbolic on $\Sch$ with topological direct sum decomposition $\Sch = M \oplus N$ into closed subspaces satisfying~(GH1)--(GH3). By~(GH2), $C_\psi(N) \supseteq N$ and $C_\psi|_N \colon N \to C_\psi(N)$ is a topological isomorphism, so the restriction of $S := (C_\psi|_N)^{-1}$ to $N$ maps $N$ into $N$. It is immediate that $C_\psi^n(S^n z) = z$ for all $z \in N$ and $n \in \N_0$. Applying~(GH3) with $m = 0$, we obtain $r \in \N_0$, $c > 0$, and $t \in ]0, 1[$ such that $\|S^n z\|_0 \le c\, t^n\, \|z\|_r$ for all $z \in N$ and $n \in \N_0$. Consequently, for every $z \in N$ and $n \in \N_0$,
\[
    \|z\|_0 = \|C_\psi^n(S^n z)\|_0 = \sup_{x \in \R} |(S^n z)(\psi_n(x))| \le \|S^n z\|_0 \le c\, t^n\, \|z\|_r.
\]
Letting $n \to \infty$ gives $\|z\|_0 = 0$, and hence $z = 0$ because $\|\bullet\|_0$ is a norm on $\Sch$. Thus $N = \{0\}$, which forces $M = \Sch$. Since both $M = \Sch$ and $N = \{0\}$ are $C_\psi$-invariant, Definition~\ref{def:gh} yields that $C_\psi$ is hyperbolic on $\Sch$ with trivial splitting ($M = \Sch$, $N = \{0\}$).

$(\text{b}) \Rightarrow (\text{c})$: This is immediate from the first estimate in~(GH3) with $M = \Sch$.

$(\text{c}) \Rightarrow (\text{a})$: Taking the closed subspaces $M := \Sch$ and $N := \{0\}$, we have $\Sch = M \oplus N$ as a topological direct sum, $C_\psi(M) \subseteq M$, and $C_\psi(N) = N$ (with $C_\psi|_N$ trivially a topological isomorphism). Conditions~(GH1) and~(GH2) therefore hold, while~(GH3) reduces to~\eqref{eq:exp-decay} on $M = \Sch$ and holds trivially on $N = \{0\}$. Hence $C_\psi$ is generalized hyperbolic on $\Sch$. \\

For the final assertion, suppose first that $\psi$ is surjective. Then $\psi_n(\R) = \R$ for all $n \in \N_0$, so $\|C_\psi^n f\|_0 = \sup_{x \in \R} |f(\psi_n(x))| = \|f\|_0$ for all $f \in \Sch$ and $n \in \N_0$. Picking any $f \in \Sch \setminus \{0\}$ (so $\|f\|_0 > 0$) and letting $n \to \infty$ shows that~\eqref{eq:exp-decay} fails for $m = 0$. Similarly, if $\psi$ has a fixed point $x_0 \in \R$, then $\psi_n(x_0) = x_0$ and hence $\|C_\psi^n f\|_0 \ge |f(x_0)|$ for all $f \in \Sch$ and $n \in \N_0$; choosing $f \in \Sch$ with $f(x_0) \ne 0$ and letting $n \to \infty$ again contradicts~\eqref{eq:exp-decay} for $m = 0$. In either case, $C_\psi$ is not generalized hyperbolic on $\Sch$ by $(\text{a}) \Leftrightarrow (\text{c})$.
\end{proof}

We now turn to the positive shadowing property. In~\cite{HR}, positive shadowing for composition operators on $\Sch$ was investigated by rescaling functions by the factor $\delta / d(f, 0)$, where $d$ is the standard Fr\'echet metric on $\Sch$. Because $d$ is not homogeneous, such a normalization does not in general produce a $\delta$-pseudotrajectory; while the fixed-point obstruction~\cite[Theorem~3]{HR} remains valid, the non-shadowing claim for polynomials of even degree~\cite[Theorem~4 and Corollary~1]{HR} is false. Below we establish both obstructions and sufficient conditions directly in terms of seminorms.
\begin{proposition}\label{prop:fixed}
Let $\psi \in C^\infty(\R)$ be a symbol for $\Sch$. If $\psi$ has a fixed point $x_0 \in \R$, then $C_\psi$ does not have the positive shadowing property on $\Sch$.
\end{proposition}

\begin{proof}
Suppose that $C_\psi$ has the positive shadowing property. Since $|u(x_0)| \le \|u\|_0$ for all $u \in \Sch$, the set $V := \{u \in \Sch : |u(x_0)| < 1\}$ is a neighborhood of $0$ in $\Sch$. Let $U$ be a neighborhood of $0$ in $\Sch$ such that every $U$-pseudotrajectory is $V$-shadowed. Because $U$ is absorbing, we can pick $g \in U$ with $g(x_0) \ne 0$ (for instance, a suitable multiple of $x \mapsto e^{-x^2}$). Define $f_0 := 0$ and
\[
    f_n := \sum_{j=0}^{n-1} C_\psi^j g, \qquad n \ge 1.
\]
Then $f_1 - C_\psi f_0 = g \in U$ and, for every $n \ge 1$,
\[
    f_{n+1} - C_\psi f_n = \sum_{j=0}^{n} C_\psi^j g - \sum_{j=0}^{n-1} C_\psi^{j+1} g = g \in U,
\]
so $(f_n)_{n \ge 0}$ is a $U$-pseudotrajectory. Let $h \in \Sch$ be a function that $V$-shadows $(f_n)_{n \ge 0}$. Since $\psi(x_0) = x_0$, we have $\psi_j(x_0) = x_0$ for all $j \ge 0$, and hence $(C_\psi^j g)(x_0) = g(x_0)$ and $(C_\psi^n h)(x_0) = h(x_0)$. Therefore, for every $n \ge 0$,
\[
    1 > |(f_n - C_\psi^n h)(x_0)| = |n\, g(x_0) - h(x_0)| \ge n |g(x_0)| - |h(x_0)| \xrightarrow[n\to\infty]{} \infty,
\]
a contradiction.
\end{proof}

\begin{proposition}\label{prop:surjective}
Let $\psi \in C^\infty(\R)$ be a surjective symbol for $\Sch$. Then $C_\psi$ does not have the positive shadowing property on $\Sch$.
\end{proposition}

\begin{proof}
By Proposition~\ref{prop:fixed}, we may assume that $\psi$ has no fixed points. Since $\psi$ is continuous, either $\psi(x) > x$ for all $x \in \R$ or $\psi(x) < x$ for all $x \in \R$. Conjugating $C_\psi$ by the topological isomorphism $Jf(x) := f(-x)$ if necessary (which satisfies $J C_\psi J^{-1} = C_{\tilde{\psi}}$ for the surjective symbol $\tilde{\psi}(x) := -\psi(-x)$ and preserves the positive shadowing property), we may assume that $\psi(x) > x$ for all $x \in \R$. \\

Set $x_0 := 0$. Using surjectivity, we choose recursively a sequence $(x_{-k})_{k \ge 0}$ such that $\psi(x_{-(k+1)}) = x_{-k}$ for all $k \ge 0$, and let $x_k := \psi_k(0)$ for $k \ge 0$. Since $\psi(x) > x$ for all $x\in\R$, we have $x_{-(k+1)} < \psi(x_{-(k+1)}) = x_{-k}$ and $x_{k+1} = \psi(x_k) > x_k$ for all $k \ge 0$, so $(x_{-k})_{k \ge 0}$ is strictly decreasing and $(x_k)_{k \ge 0}$ is strictly increasing. Neither sequence can converge to a finite limit (which by continuity would be a fixed point of $\psi$), hence $x_{-k} \to -\infty$ and $x_k \to +\infty$ as $k \to \infty$. \\

Suppose for contradiction that $C_\psi$ has the positive shadowing property. For the neighborhood $V := \{f \in \Sch : \|f\|_1 < 1\}$ of $0$, choose a neighborhood $U$ of $0$ in $\Sch$ associated with $V$ (as in Definition \ref{def:shadowing}). Since $U$ is absorbing, we can pick $u \in U$ such that $u(x)\geq 0$ for all $x\in\R$ and $u(0)>0$ (for instance, a suitable multiple of $x \mapsto e^{-x^2}$). Define $f_0 := 0$ and $f_n := \sum_{j=0}^{n-1} C_\psi^j u$ for $n \ge 1$; then $f_{n+1} - C_\psi f_n = u \in U$ for all $n \ge 0$, so $(f_n)_{n \ge 0}$ is a $U$-pseudotrajectory. Let $h \in \Sch$ be a function that $V$-shadows $(f_n)_{n \ge 0}$.\\

For each $n \ge 2$, set $m_n := \lfloor n / 2 \rfloor \in \{1, \dots, n - 1\}$, so that both $m_n \to \infty$ and $n - m_n \to \infty$ as $n \to \infty$. Clearly, $\psi_{m_n}(x_{-m_n}) = 0$, and therefore
\[
    \psi_n(x_{-m_n}) = \psi_{n-m_n}(\psi_{m_n}(x_{-m_n})) = \psi_{n-m_n}(0) = x_{n-m_n} \xrightarrow[n\to\infty]{} +\infty.
\]
Since $h \in \Sch$, it follows that $h(\psi_n(x_{-m_n})) \to 0$ as $n \to \infty$. On the other hand, because $u(y) \ge 0$ for all $y\in\R$ and $1 \le m_n \le n - 1$, we have that
\[
    f_n(x_{-m_n}) = \sum_{j=0}^{n-1} u(\psi_j(x_{-m_n})) \ge u(\psi_{m_n}(x_{-m_n})) = u(0) > 0.
\]
Choosing $n\in\N$ large enough so that $|h(\psi_n(x_{-m_n}))| \le \frac{u(0)}{2}$, we obtain that $$f_n(x_{-m_n}) - h(\psi_n(x_{-m_n})) \ge \frac{u(0)}{2}$$ and consequently,
\[
    1 > \|f_n - C_\psi^n h\|_1
    \ge (1 + |x_{-m_n}|)\, |f_n(x_{-m_n}) - h(\psi_n(x_{-m_n}))|
    \ge (1 + |x_{-m_n}|)\, \frac{u(0)}{2}
    \xrightarrow[n\to\infty]{} \infty,
\]
a contradiction.
\end{proof}

In contrast to the Banach space setting, where expansivity and shadowing together characterize hyperbolicity for invertible operators~\cite{BCDMP}, their positive counterparts never hold simultaneously for composition operators on $\Sch$.

\begin{corollary}\label{cor:mutex}
No continuous composition operator $C_\psi:\Sch\to \Sch$ can simultaneously be positively topologically expansive and have the positive shadowing property.
\end{corollary}

\begin{proof}
If $C_\psi$ is positively topologically expansive, then $\psi$ is surjective by Corollary~\ref{cor:nonsurj}, hence $C_\psi$ lacks the positive shadowing property by Proposition~\ref{prop:surjective}.
\end{proof}

\begin{theorem}\label{prop:escape}
Let $\psi \in C^\infty(\R)$ be a symbol for $\Sch$. If $C_\psi$ has the positive shadowing property on $\Sch$, then $\psi$ has no fixed points, is not surjective, and for every $x_0 \in \R$ there exist constants $c > 0$, $\delta > 0$, and $n_1 \in \N$ such that
\[
    |\psi_n(x_0)| \ge c\, n^\delta \qquad \text{for all } n \ge n_1.
\]
\end{theorem}

\begin{proof}
By Propositions~\ref{prop:fixed} and~\ref{prop:surjective}, $\psi$ has no fixed points and is not surjective. By continuity, either $\psi(x) > x$ for all $x \in \R$ or $\psi(x) < x$ for all $x \in \R$. Conjugating $C_\psi$ by $Jf(x) := f(-x)$ if necessary (which replaces $\psi$ by $\tilde{\psi}(x) := -\psi(-x)$, preserves the positive shadowing property, and satisfies $|\tilde{\psi}_n(-x_0)| = |\psi_n(x_0)|$), we may assume that $\psi(x) > x$ for all $x \in \R$. Fix $x_0 \in \R$ and set $x_n := \psi_n(x_0)$ for $n \in \N_0$; then $(x_n)_{n \ge 0}$ is strictly increasing and $x_n \to +\infty$ (since a finite limit would be a fixed point of $\psi$). For each $k \in \N_0$, define
\[
    c_k := \#\{j \in \N_0 : x_j \in [2^k, 2^{k+1}[\} < \infty.
\]

Suppose first that there exist $C > 0$ and $N \in \N$ such that $c_k \le C 2^{kN}$ for all $k \in \N_0$. Put $n_0 := \#\{j \in \N_0 : x_j < 1\} < \infty$. Since $]-\infty, 2^K[$ is the disjoint union of $]-\infty, 1[$ and $[2^k, 2^{k+1}[$ for $0 \le k \le K - 1$, we have that 
\[
    \#\{j \in \N_0 : x_j < 2^K\}
    = n_0 + \sum_{k=0}^{K-1} c_k
    \le n_0 + C \sum_{k=0}^{K-1} 2^{kN}
    = n_0 + C \frac{2^{KN} - 1}{2^N - 1}
    \le (n_0 + C) \hspace{0.03cm}2^{KN}
    =: C'\hspace{0.03cm} 2^{KN}, 
\] for every $K \in \N$. Set $n_1 := \lceil C' \hspace{0.03cm}2^N \rceil \in \N$. For any integer $n \ge n_1$, we have $n \ge C' 2^N$, so there exists $K \in \N$ such that
\[
    C'\hspace{0.03cm} 2^{KN} \le n < C' \hspace{0.03cm}2^{(K+1)N}.
\]
In particular, $\#\{j \in \N_0 : x_j < 2^K\} \le C'\hspace{0.04cm} 2^{KN} \le n$. If we had $x_n < 2^K$, then since $x_0 < x_1 < \dots < x_n$, all $n + 1$ terms $x_0, x_1, \dots, x_n$ would be less than $2^K$, giving $\#\{j \in \N_0 : x_j < 2^K\} \ge n + 1$, a contradiction. Hence $x_n \ge 2^K$. Finally, from $n < C'\hspace{0.04cm} 2^{(K+1)N} = C' \hspace{0.04cm}(2^{K+1})^N$ we obtain $$2^{K+1} > \left(\frac{n}{C'}\right)^{1/N},$$ and therefore
\[
    |\psi_n(x_0)| = x_n \ge 2^K > \frac{1}{2}\hspace{0.04cm} (C')^{-1/N} \hspace{0.04cm}n^{1/N},
\]
which gives the desired polynomial lower bound with $c := \frac{1}{2}(C')^{-1/N}$ and $\delta := 1/N$.\\

Assume now, for contradiction, that no such constants $C, N$ exist; equivalently, $$\sup_{k \ge 0} c_k \hspace{0.04cm}2^{-jk} = \infty,$$ for every $j \in \N$. Since only finitely many indices $k$ lie below any given threshold, we can recursively choose a strictly increasing sequence $(k_j)_{j \ge 1}$ in $\N$ with $k_{j+1} \ge k_j + 3$ and $c_{k_j} \ge 2^{j k_j}$ for all $j \ge 1$. Pick $\phi \in C_c^\infty(\R)$ with $\phi \ge 0$, $\phi \equiv 1$ on $[1, 2]$, and $\supp(\phi) \subset ]\frac{1}{2}, \frac{5}{2}[$, and define
\[
    w(x) := \sum_{j=1}^{\infty} 2^{-j k_j} \hspace{0.03cm}\phi(2^{-k_j} x), \qquad x \in \R.
\]
For each $j \ge 1$, define the open interval
\[
    I_j := \left]2^{k_j - 1}, \frac{5}{2} 2^{k_j}\right[.
\]
Since $\supp(\phi) \subset ]\frac{1}{2}, \frac{5}{2}[$, the $j$-th summand $x \mapsto 2^{-j k_j} \hspace{0.03cm}\phi(2^{-k_j} x)$ has compact support contained in $I_j$. Because $k_{j+1} \ge k_j + 3$, we have $\frac{5}{2}\hspace{0.03cm} 2^{k_j} < 4 \hspace{0.03cm}\cdot 2^{k_j} \le 2^{k_{j+1}-1}$ and $2^{k_j - 1} \to +\infty$ as $j \to \infty$, so the intervals $(I_j)_{j \ge 1}$ are pairwise disjoint and form a locally finite family in $\R$. Hence $w \in C^\infty(\R)$ and $w$ vanishes on an open neighborhood of every point outside $\bigcup_{j=1}^{\infty} I_j$, which implies $w^{(m)}(x) = 0$ for all $x \in \R \setminus \bigcup_{j=1}^{\infty} I_j$ and all $m \in \N_0$.\\

Moreover, for each $j \ge 1$ and every $x \in I_j$, $w(x) = 2^{-j k_j}\hspace{0.03cm} \phi(2^{-k_j} x)$. Since $k_j \ge 1$ and $0 < x < \frac{5}{2} \hspace{0.03cm}2^{k_j}$ for all $x \in I_j$, we have $1 + |x| < 1 + \frac{5}{2} \hspace{0.03cm}2^{k_j} \le \frac{7}{2} \hspace{0.03cm}2^{k_j}$ and $$|w^{(m)}(x)| = 2^{-(j+m)k_j} \hspace{0.03cm}|\phi^{(m)}(2^{-k_j}\hspace{0.03cm} x)| \le 2^{-(j+m)k_j} \hspace{0.03cm}\|\phi^{(m)}\|_\infty,$$ for every $m \in \N_0$. Therefore, for all $M, m \in \N_0$,
\[
    \sup_{x \in I_j} (1 + |x|)^M \hspace{0.03cm}|w^{(m)}(x)|
    \le \left(\frac{7}{2}\right)^M\hspace{0.03cm} 2^{(M - j - m)k_j} \hspace{0.03cm}\|\phi^{(m)}\|_\infty
    \xrightarrow[j\to\infty]{} 0.
\]
Since $(1 + |x|)^M\hspace{0.03cm} |w^{(m)}(x)| = 0$ for $x \notin \bigcup_{j=1}^{\infty} I_j$, we conclude that $\sup_{x \in \R} (1 + |x|)^M \hspace{0.05cm}|w^{(m)}(x)| < \infty$ for all $M, m \in \N_0$, and hence $w \in \Sch$. \\

Let $V := \{g \in \Sch : |g(x_0)| < 1\}$ (which is a neighborhood of $0$ since $|g(x_0)| \le \|g\|_0$) and let $U$ be a neighborhood of $0$ in $\Sch$ associated with $V$ (as in Definition \ref{def:shadowing}). Since $U$ is absorbing, choose $\lambda > 0$ such that $u := \lambda w \in U$, and consider the $U$-pseudotrajectory $f_0 := 0$, $f_n := \sum_{i=0}^{n-1} C_\psi^i u$ ($n \ge 1$), which satisfies $f_{n+1} - C_\psi f_n = u \in U$ for all $n \ge 0$. If $h \in \Sch$ $V$-shadows $(f_n)_{n \ge 0}$, then $f_n - C_\psi^n h \in V$ for all $n \ge 0$. Since $f_n(x_0) = \sum_{i=0}^{n-1} u(\psi_i(x_0)) = \lambda \sum_{i=0}^{n-1} w(x_i)$ and $(C_\psi^n h)(x_0) = h(\psi_n(x_0)) = h(x_n)$, we obtain, for every $n \ge 1$,
\[
    1 > |(f_n - C_\psi^n h)(x_0)| = \left|\lambda \sum_{i=0}^{n-1} w(x_i) - h(x_n)\right|.
\]
Therefore, $$\sum_{i=0}^{n-1} w(x_i) < \frac{1 + |h(x_n)|}{\lambda} \le \frac{1 + \|h\|_0}{\lambda},$$ for every $n\geq 1$. On the other hand, for each $j \ge 1$ we have $[2^{k_j}, 2^{k_j+1}[ \subset I_j$. Set
\[
    A_j := \{i \in \N_0 : x_i \in [2^{k_j}, 2^{k_j+1}[\}, \qquad j \ge 1.
\]
Clearly, $(A_j)_{j \ge 1}$ are pairwise disjoint finite subsets of $\N_0$; moreover, $\# A_j = c_{k_j} \ge 2^{j k_j} \ge 1$. For every $j \ge 1$ and every $i \in A_j$, we have $x_i \in I_j$ (so $w(x_i) = 2^{-j k_j} \hspace{0.05cm}\phi(2^{-k_j} x_i)$) and $2^{-k_j}\hspace{0.03cm} x_i \in [1, 2[ \subset [1, 2]$, hence $\phi(2^{-k_j} \hspace{0.03cm}x_i) = 1$ and therefore $w(x_i) = 2^{-j k_j}$.\\

Now fix $L \in \N$. Choose $n > \max \bigcup_{j=1}^{L} A_j$, which implies that $\bigcup_{j=1}^{L} A_j \subseteq \{0, 1, \dots, n - 1\}$. Since $w(y) \ge 0$ for all $y\in\R$ and $A_1, \dots, A_L$ are pairwise disjoint, it follows that
\[
    \sum_{i=0}^{\infty} w(x_i)
    \ge \sum_{i=0}^{n-1} w(x_i)
    \ge \sum_{j=1}^{L} \sum_{i \in A_j} w(x_i)
    = \sum_{j=1}^{L} (\# A_j)\, 2^{-j k_j}
    = \sum_{j=1}^{L} c_{k_j} \hspace{0.03cm}2^{-j k_j}
    \ge \sum_{j=1}^{L} 1 = L.
\]
Since $L \in \N$ is arbitrary, the series $\sum_{i=0}^{\infty} w(x_i)$ diverges, a contradiction.
\end{proof}

We now turn to sufficient conditions.

\begin{proposition}\label{prop:summable}
Let $\psi \in C^\infty(\R)$ be a symbol for $\Sch$. Suppose that for every $m \in \N_0$ there exists $r \in \N_0$ such that
\[
    M_m := \sum_{n=0}^{\infty} \sup_{\|f\|_r \le 1} \|C_\psi^n f\|_m < \infty.
\]
Then $C_\psi$ has the positive shadowing property on $\Sch$.
\end{proposition}

\begin{proof}
Let $V$ be a neighborhood of $0$ in $\Sch$. Choose $m \in \N_0$ and $\varepsilon > 0$ such that $$\{g \in \Sch : \|g\|_m < \varepsilon\} \subseteq V.$$ Let $r \in \N_0$ be such that $M_m < \infty$, and define the neighborhood of $0$ in $\Sch$ $$U := \{u \in \Sch : \|u\|_r < \frac{\varepsilon}{M_m + 1}\}.$$ For any $U$-pseudotrajectory $(f_n)_{n \ge 0}$, set $u_j := f_{j+1} - C_\psi f_j \in U$ ($j \ge 0$). Clearly, we have
\[
    f_n - C_\psi^n f_0 = \sum_{j=0}^{n-1} C_\psi^{n-1-j} u_j, \qquad \forall n \ge 1.
\]
First, we claim that for every $k \in \N_0$ and every $g \in \Sch$,
\begin{equation}\label{claimaux1}
    \|C_\psi^k g\|_m \le \left(\sup_{\|f\|_r \le 1} \|C_\psi^k f\|_m\right) \|g\|_r.
\end{equation}
Note that the supremum on the right-hand side is finite (at most $M_m < \infty$). If $g = 0$, then $C_\psi^k g = 0$ and $\|g\|_r = 0$, so both sides vanish. If $g \ne 0$, then $\|g\|_r > 0$ because $\|\bullet\|_r$ is a norm on $\Sch$. Setting $\tilde{g} := \frac{g}{\|g\|_r}  \in \Sch$, we have $\|\tilde{g}\|_r = 1$, and by the linearity of $C_\psi^k$ and the homogeneity of $\|\bullet\|_m$,
\[
    \|C_\psi^k g\|_m
    = \bigl\|C_\psi^k\bigl(\|g\|_r \hspace{0.03cm}\tilde{g}\bigr)\bigr\|_m
    = \|g\|_r \|C_\psi^k \tilde{g}\|_m
    \le \left(\sup_{\|f\|_r \le 1} \|C_\psi^k f\|_m\right) \|g\|_r,
\]
which proves the claim. \\

Set $k := n - 1 - j$. The claim \eqref{claimaux1} applied to $u_{n-1-k}$, gives that
\begin{align*}
    \|f_n - C_\psi^n f_0\|_m
    &\le \sum_{j=0}^{n-1} \|C_\psi^{n-1-j} u_j\|_m
     = \sum_{k=0}^{n-1} \|C_\psi^k u_{n-1-k}\|_m \\
    &\le \sum_{k=0}^{n-1} \left(\sup_{\|f\|_r \le 1} \|C_\psi^k f\|_m\right) \|u_{n-1-k}\|_r \\
    &\le \frac{\varepsilon}{M_m + 1} \sum_{k=0}^{n-1} \sup_{\|f\|_r \le 1} \|C_\psi^k f\|_m
    \\ &\le M_m \hspace{0.03cm}\frac{\varepsilon}{M_m + 1} < \varepsilon,
\end{align*}
for each $n \ge 1,$ while $\|f_0 - C_\psi^0 f_0\|_m = 0 < \varepsilon$. Thus the orbit of $h := f_0$ $V$-shadows $(f_n)_{n \ge 0}$.
\end{proof}
We have the following consequence: 

\begin{corollary}\label{cor:gh-implies-shad}
If a composition operator $C_\psi$ is generalized hyperbolic on $\Sch$, then $C_\psi$ has the positive shadowing property on $\Sch$.
\end{corollary}

\begin{proof}
By Proposition~\ref{prop:gh}, for every $m \in \N_0$ there exist $r \in \N_0$, $c > 0$, and $t \in ]0, 1[$ satisfying~\eqref{eq:exp-decay}. Hence $$\sum_{n=0}^{\infty} \sup_{\|f\|_r \le 1} \|C_\psi^n f\|_m \le \frac{c}{1-t} < \infty,$$ and Proposition~\ref{prop:summable} applies.
\end{proof}

We first give a self-contained proof of generalized hyperbolicity and positive shadowing for the polynomial $\psi(x) = x^2 + 1$:

\begin{example}\label{ex:x2plus1}
Consider $\psi(x) = x^2 + 1$. For each $n \ge 1$, the iterate $\psi_n$ is an even polynomial of degree $2^n$ with non-negative coefficients, that is
\[
    \psi_n(x) = \sum_{k=0}^{2^n} a_k x^k, \qquad a_k \ge 0.
\]
Clearly, $\psi_n(x) \ge |x|$ for all $n \ge 1$. It holds that $\psi_n(x) \ge \psi_n(0) \ge 2^{2^{n-2}}$ for all $n \ge 2$ and $x \in \R$. Indeed, $\psi_2(0) = 2 = 2^{2^0}$, and if $\psi_n(0) \ge 2^{2^{n-2}}$ for some $n \ge 2$, then $$\psi_{n+1}(0) = (\psi_n(0))^2 + 1 > (\psi_n(0))^2 \ge (2^{2^{n-2}})^2 = 2^{2^{n-1}}.$$

Given $n \ge 1$ and $j \ge 1$, differentiating $j$ times yields
\[
    \psi_n^{(j)}(x) = \sum_{k=j}^{2^n} k(k-1)\cdots(k-j+1)\hspace{0.04cm} a_k\hspace{0.04cm} x^{k-j}.
\]
Since $k(k-1)\cdots(k-j+1) \le k^j \le (2^n)^j = 2^{nj}$ for all $j \le k \le 2^n$, we distinguish two cases:
\begin{itemize}
    \item If $|x| \ge 1$, then $|x|^{k-j} \le |x|^k$ and $a_k \ge 0$, so the evenness of $\psi_n$ and $\psi_n(x) \ge 1$ imply
    \[
        |\psi_n^{(j)}(x)| \le 2^{nj}\hspace{0.03cm} \sum_{k=j}^{2^n} a_k \hspace{0.03cm} |x|^k \le 2^{nj} \hspace{0.03cm} \psi_n(|x|) = 2^{nj}\hspace{0.03cm}  \psi_n(x) \le 2^{nj+1} \hspace{0.03cm} (\psi_n(x))^2.
    \]
    \item If $|x| \le 1$, then since all coefficients of $\psi_n^{(j)}$ are non-negative, its modulus on $[-1, 1]$ attains its maximum at $x = 1$. Applying the previous case at $x = 1$ gives
    \[
        |\psi_n^{(j)}(x)| \le \psi_n^{(j)}(1) \le 2^{nj} \psi_n(1).
    \]
    Because $\psi(0) = 1$, we have $\psi_n(1) = \psi_n(\psi(0)) = \psi_{n+1}(0) = (\psi_n(0))^2 + 1$. As $\psi_n(x) \ge \psi_n(0) \ge 1$ for all $x \in \R$, it follows that $(\psi_n(0))^2 + 1 \le 2(\psi_n(0))^2 \le 2(\psi_n(x))^2$, and hence $|\psi_n^{(j)}(x)| \le 2^{nj+1}(\psi_n(x))^2$.
\end{itemize}

Thus $|\psi_n^{(j)}(x)| \le 2^{nj+1}(\psi_n(x))^2$ for all $x \in \R$. Fix $m \in \N_0$ and set $r := 3m + 1$. For every $1 \le j \le m$ and every $(k_1, \dots, k_j) \in \N_0^j$ so that $\sum_{l=1}^j k_l = k$ and $\sum_{l=1}^j l k_l = j$, we have
\[
    \prod_{l=1}^{j} |\psi_n^{(l)}(x)|^{k_l} \le 2^{nj + k} (\psi_n(x))^{2k} \le 2^{nm + m} (1 + \psi_n(x))^{2m}.
\]
Using $(1 + |x|)^m \le (1 + \psi_n(x))^m$ and also that, for every $0 \le k \le m$, $x \in \R$, and $n \in \N$,
$$|f^{(k)}(\psi_n(x))| \le \frac{\|f\|_{3m+1}}{(1 + \psi_n(x))^{3m+1}},$$
we apply Fa\`a di Bruno's formula for each $1 \le j \le m$, $n \ge 1$, and $x \in \R$ to obtain
\begin{align*}
    |(C_\psi^n f)^{(j)}(x)|
    &\le \sum_{k=1}^{j} |f^{(k)}(\psi_n(x))|
    \sum_{\substack{k_1,\dots,k_j \in \N_0 \\ k_1+\dots+k_j = k \\ k_1+2k_2+\dots+jk_j = j}}
    \frac{j!}{k_1!\cdots k_j! \prod_{l=1}^{j} (l!)^{k_l}}
    \prod_{l=1}^{j} |\psi_n^{(l)}(x)|^{k_l} \\
    &\le A_j \hspace{0.04cm}2^{nm} \hspace{0.04cm}\frac{(1 + \psi_n(x))^{2m}}{(1 + \psi_n(x))^{3m+1}} \hspace{0.03cm}\|f\|_{3m+1},
\end{align*}
where
\[
    A_j := 2^m \sum_{k=1}^{j}
    \sum_{\substack{k_1,\dots,k_j \in \N_0 \\ k_1+\dots+k_j = k \\ k_1+2k_2+\dots+jk_j = j}}
    \frac{j!}{k_1!\cdots k_j! \prod_{l=1}^{j} (l!)^{k_l}}.
\]
Setting $A_0 := 1$ and $C_m := \max_{0 \le j \le m} A_j \ge 1$, the same bound holds trivially for $j = 0$. Multiplying by $(1 + |x|)^m \le (1 + \psi_n(x))^m$, we conclude that for every $0 \le j \le m$, $n \ge 1$, and $x \in \R$,
\[
    (1 + |x|)^m \hspace{0.04cm}|(C_\psi^n f)^{(j)}(x)| \le C_m \hspace{0.04cm}2^{nm} \hspace{0.04cm}\frac{(1 + \psi_n(x))^{3m}}{(1 + \psi_n(x))^{3m+1}} \|f\|_{3m+1} = \frac{C_m \hspace{0.03cm}2^{nm}}{1 + \psi_n(x)} \|f\|_{3m+1}.
\]

Since $\psi_n(x) \ge 2^{2^{n-2}}$ for all $n \ge 2$ and $x \in \R$, we have
\[
    \|C_\psi^n f\|_m \le \frac{C_m \hspace{0.03cm}2^{nm}}{1 + 2^{2^{n-2}}} \|f\|_{3m+1} \qquad (n \ge 2).
\]
Together with $\|C_\psi^0 f\|_m = \|f\|_m \le \|f\|_{3m+1}$ and $\|C_\psi f\|_m \le C_m \hspace{0.03cm}2^m \|f\|_{3m+1}$, this implies that~\eqref{eq:exp-decay} holds (for instance, with $t = 1/2$ and a suitable constant $c > 0$). Therefore $C_\psi$ is generalized hyperbolic by Proposition~\ref{prop:gh} and has the positive shadowing property on $\Sch$ by Corollary~\ref{cor:gh-implies-shad}, contradicting~\cite[Theorem~4 and Corollary~1]{HR}.
\end{example}

Combining our criteria with the characterization of power-boundedness in~\cite{FGJ}, we obtain a complete classification of generalized hyperbolicity and positive shadowing for all polynomial symbols.

\begin{theorem}\label{prop:poly-dichotomy}
Let $\psi$ be a non-constant polynomial. The following statements are equivalent:
\begin{enumerate}
    \item[(i)] $C_\psi$ is generalized hyperbolic on $\Sch$;
    \item[(ii)] $C_\psi$ has the positive shadowing property on $\Sch$;
    \item[(iii)] $\psi$ has even degree $d \ge 2$ and no fixed points.
\end{enumerate}
\end{theorem}
\begin{proof}
The implication $(\text{i}) \Rightarrow (\text{ii})$ is Corollary~\ref{cor:gh-implies-shad}. If~(ii) holds, then by Propositions~\ref{prop:fixed} and~\ref{prop:surjective} the polynomial $\psi$ has no fixed points and is not surjective; since every polynomial of odd degree is surjective, $\psi$ must have even degree $d \ge 2$ and no fixed points, giving~(iii).\\

Assume now that~(iii) holds, and write $\psi(x) = a_d x^d + \dots + a_0$ with even $d \ge 2$ and $a_d\not=0$. Conjugating $C_\psi$ by $Jf(x) = f(-x)$ if necessary (which replaces $\psi$ by $\tilde{\psi}(x) = -\psi(-x)$, whose leading coefficient is $-a_d$, and preserves generalized hyperbolicity), we may assume that $a_d > 0$. Since $\psi(x) - x \to +\infty$ as $|x| \to \infty$ and $\psi$ has no fixed points, we have $\delta := \inf_{x \in \R} (\psi(x) - x) > 0$ and $m_0 := \inf_{x \in \R} \psi(x) > -\infty$. Let $c := a_d / 2 > 0$ and choose $R_1 \ge 1$ such that
\begin{equation}\label{eq:R1}
    \psi(y) \ge c |y|^d \ge |y| \qquad \text{for all } |y| \ge R_1.
\end{equation}
Since $\psi(y) > y$ for all $y \in \R$, it follows from~\eqref{eq:R1} that $\psi_n(x) \ge \psi(x) \ge |x|$ whenever $|x| \ge R_1$ and $n \ge 1$, while for $|x| < R_1$ we trivially have $1 + |x| \le (1 + R_1)(1 + |\psi_n(x)|)$. Thus
\[
    1 + |x| \le (1 + R_1)(1 + |\psi_n(x)|) \qquad \text{for all } x \in \R \text{ and } n \ge 1.
\]
Now pick $R \ge R_1$ such that $c^{1/(d-1)} R \ge 2$, and choose $N_0 \in \N$ so that $m_0 + (N_0 - 1)\delta \ge R$. Because $\psi_1(x) \ge m_0$ and $\psi_{k+1}(x) \ge \psi_k(x) + \delta$ for all $k \ge 1$ and $x \in \R$, an easy induction gives $\psi_k(x) \ge m_0 + (k - 1)\delta$ for all $k \ge 1$. In particular, $(\psi_k(x))_{k \ge 1}$ is strictly increasing and
\[
    \psi_n(x) \ge \psi_{N_0}(x) \ge R \ge R_1 \qquad \text{for all } n \ge N_0 \text{ and } x \in \R.
\]
Setting $u_n(x) := c^{1/(d-1)} \psi_n(x)$ for $n \ge N_0$, we prove by induction on $n \ge N_0$ that
\begin{equation}\label{auxun}
    u_n(x) \ge 2^{d^{n-N_0}} \qquad \text{for all } x \in \R.
\end{equation}
For $n = N_0$, since $\psi_{N_0}(x) \ge R$ and $c^{1/(d-1)} R \ge 2$, we have
\[
    u_{N_0}(x) \ge c^{1/(d-1)} R \ge 2 = 2^{d^{N_0 - N_0}}.
\]
Assume that~\eqref{auxun} holds for some $n \ge N_0$. Since $\psi_n(x) \ge R \ge R_1 \ge 1$, applying~\eqref{eq:R1} at $y = \psi_n(x)$ gives $\psi(\psi_n(x)) \ge c\, (\psi_n(x))^d$. Using $c^{1/(d-1)} c = c^{d/(d-1)}$, we obtain
\[
    u_{n+1}(x) = c^{1/(d-1)}\hspace{0.04cm} \psi(\psi_n(x)) \ge c^{1/(d-1)} \hspace{0.03cm}c\, (\psi_n(x))^d = \bigl(c^{1/(d-1)} \hspace{0.03cm}\psi_n(x)\bigr)^d = (u_n(x))^d.
\]
By the induction hypothesis, it follows that
\[
    u_{n+1}(x) \ge \bigl(2^{d^{n-N_0}}\bigr)^d = 2^{d^{(n+1)-N_0}} \qquad \text{for all } x \in \R,
\]
completing the induction. Therefore, it holds:
\begin{equation}\label{eq:double-exp}
    \psi_n(x) \ge c^{-1/(d-1)}\hspace{0.04cm} 2^{d^{n-N_0}} \qquad \text{for all } n \ge N_0 \text{ and } x \in \R.
\end{equation}

On the other hand, since $\psi$ is a polynomial of even degree without fixed points, $C_\psi$ is power-bounded on $\Sch$ (\cite[Theorem 3.11]{FGJ}). By \cite[Proposition 3.9]{FGJ}, for every $j \in \N$ there exist constants $C_j, p_j > 0$ such that
\[
    |\psi_n^{(j)}(x)| \le C_j \hspace{0.04cm} (1 + \psi_n(x)^2)^{p_j} \le C_j\hspace{0.04cm} (1 + |\psi_n(x)|)^{2 p_j} \qquad \forall n \ge 1,\; \forall x \in \R.
\]
Fix $m \in \N_0$, set $P_m := 0$ if $m = 0$ and $P_m := \max_{1 \le \ell \le m} p_\ell$ if $m \ge 1$, and choose an integer $q_m \ge m + 2m P_m$. Put $r := q_m + 1$. Note that $r \ge m + 1 > m$, so for every $0 \le k \le m$, $n \ge 1$, and $x \in \R$, the definition of $\|\bullet\|_r$ gives
\begin{equation}\label{auxfk}
    |f^{(k)}(\psi_n(x))| \le \frac{\|f\|_r}{(1 + |\psi_n(x)|)^{q_m + 1}}.
\end{equation}
For $j = 0$, using $1 + |x| \le (1 + R_1)(1 + |\psi_n(x)|)$ together with $m \le q_m$, we obtain
\[
    (1 + |x|)^m \hspace{0.03cm}|(C_\psi^n f)(x)|
    \le (1 + R_1)^m \hspace{0.03cm}\frac{(1 + |\psi_n(x)|)^m}{(1 + |\psi_n(x)|)^{q_m + 1}} \hspace{0.03cm}\|f\|_r
    \le \frac{(1 + R_1)^m}{1 + |\psi_n(x)|} \hspace{0.03cm}\|f\|_r.
\]
Now suppose $m \ge 1$ and fix $1 \le j \le m$. By Fa\`a di Bruno's formula,
\[
    (C_\psi^n f)^{(j)}(x)
    = \sum_{k=1}^{j} f^{(k)}(\psi_n(x))
    \sum_{\substack{k_1,\dots,k_j \in \N_0 \\ k_1+\dots+k_j = k \\ k_1+2k_2+\dots+jk_j = j}}
    \frac{j!}{k_1!\cdots k_j!} \prod_{\ell=1}^{j} \left(\frac{\psi_n^{(\ell)}(x)}{\ell!}\right)^{k_\ell}.
\]
For each $(k_1, \dots, k_j) \in \N_0^j$ with $\sum_{\ell=1}^j k_\ell = k \le j \le m$, we have that
\[
    2 \hspace{0.03cm}\sum_{\ell=1}^{j} p_\ell \hspace{0.03cm}k_\ell \le 2\hspace{0.03cm} P_m \hspace{0.03cm}\sum_{\ell=1}^{j} k_\ell = 2 \hspace{0.03cm}k\hspace{0.03cm} P_m \le 2\hspace{0.03cm} m\hspace{0.03cm} P_m,
\] as $p_\ell \le P_m$ for $1 \le \ell \le j$. Consequently,
\[
    \prod_{\ell=1}^{j} \left|\frac{\psi_n^{(\ell)}(x)}{\ell!}\right|^{k_\ell}
    \le \left(\prod_{\ell=1}^{j} \left(\frac{C_\ell}{\ell!}\right)^{k_\ell}\right) (1 + |\psi_n(x)|)^{2 \sum_{\ell=1}^{j} p_\ell k_\ell}
    \le \left(\prod_{\ell=1}^{j} \left(\frac{C_\ell}{\ell!}\right)^{k_\ell}\right) (1 + |\psi_n(x)|)^{2 m P_m}.
\]
Setting
\[
    A_j := \sum_{k=1}^{j}
    \sum_{\substack{k_1,\dots,k_j \in \N_0 \\ k_1+\dots+k_j = k \\ k_1+2k_2+\dots+jk_j = j}}
    \frac{j!}{k_1!\cdots k_j!} \prod_{\ell=1}^{j} \left(\frac{C_\ell}{\ell!}\right)^{k_\ell},
\]
and using \eqref{auxfk}, we deduce that
\[
    |(C_\psi^n f)^{(j)}(x)|
    \le A_j \hspace{0.03cm}\frac{(1 + |\psi_n(x)|)^{2m P_m}}{(1 + |\psi_n(x)|)^{q_m + 1}} \hspace{0.03cm}\|f\|_r.
\]
Multiplying by $(1 + |x|)^m\hspace{0.05cm} \le (1 + R_1)^m (1 + |\psi_n(x)|)^m$ and using $m + 2m\hspace{0.03cm} P_m \le q_m$ gives
\[
    (1 + |x|)^m \hspace{0.05cm}|(C_\psi^n f)^{(j)}(x)|
    \le (1 + R_1)^m \hspace{0.05cm}A_j \frac{(1 + |\psi_n(x)|)^{m + 2m P_m}}{(1 + |\psi_n(x)|)^{q_m + 1}} \hspace{0.04cm}\|f\|_r
    \le \frac{(1 + R_1)^m \hspace{0.04cm}A_j}{1 + |\psi_n(x)|} \hspace{0.03cm}\|f\|_r.
\]
Putting $A_0 := 1$ and $K_m := (1 + R_1)^m \hspace{0.04cm}\max_{0 \le j \le m} A_j \ge 1$ (which is independent of $n$, $x$, and $f$), we conclude that
\[
    (1 + |x|)^m |(C_\psi^n f)^{(j)}(x)| \le \frac{K_m}{1 + |\psi_n(x)|} \hspace{0.03cm}\|f\|_r
\]
for every $0 \le j \le m$, $n \ge 1$, and $x \in \R$.\\

Combining this estimate with~\eqref{eq:double-exp} for $n \ge N_0$, the bound $\|C_\psi^n f\|_m \le K_m \|f\|_r$ for $1 \le n < N_0$, and $\|C_\psi^0 f\|_m = \|f\|_m \le \|f\|_r$, we see that~\eqref{eq:exp-decay} holds (for instance, with $t = 1/2$ and a suitable constant $c > 0$). Hence $C_\psi$ is generalized hyperbolic by Proposition~\ref{prop:gh}.
\end{proof}

We need the following auxiliary result, for which we include a proof for the sake of completeness. \begin{lemma}\label{lem:log-schwartz}
The function $f \colon \R \to \R$ defined by
\[
    f(t) := \begin{cases}
        e^{-(\log t)^2}, & t > 0, \\
        0, & t \le 0,
    \end{cases}
\]
belongs to $\Sch$.
\end{lemma}
\begin{proof}
 Note first that for every polynomial $P$ and every $a \in \R$,
\begin{equation}\label{eq:gauss-log-limit}
    \lim_{|u| \to \infty} |P(u)| e^{au - u^2} = 0.
\end{equation}
Indeed, whenever $|u| \ge 2|a| + 1$, we have $|a| \le \frac{1}{2}|u|$, therefore: $$au - u^2 \le |a||u| - u^2 \le -\frac{1}{2}u^2 \le -\frac{1}{2}|u|,$$ and hence $$|P(u)| e^{au - u^2} \le |P(u)| e^{-|u|/2} \to 0,$$ as $|u| \to \infty$.\\

Let $g(t) := e^{-(\log t)^2}$ for $t > 0$. Obviously $g \in C^\infty(]0, \infty[)$, and by induction on $j \in \N_0$ there exists a polynomial $P_j$ such that
\begin{equation}\label{eq:log-deriv}
    g^{(j)}(t) = t^{-j}\hspace{0.05cm} P_j(\log t) \hspace{0.05cm}e^{-(\log t)^2} \qquad \text{for all } t > 0.
\end{equation}
It is trivially true for $j=0$. We now assume~\eqref{eq:log-deriv} for a given $j \in \N_0$. Then
\[
    g^{(j+1)}(t)
    = t^{-(j+1)} \bigl(P_j'(\log t) - (2\log t + j) P_j(\log t)\bigr) e^{-(\log t)^2},
\] for all $t>0$, so~\eqref{eq:log-deriv} holds for $j + 1$ with the polynomial $P_{j+1}(u) := P_j'(u) - (2u + j) P_j(u)$. \\

We next prove by induction on $j \in \N_0$ that $f \in C^j(\R)$ with $f^{(j)}(t) = 0$ for all $t \le 0$ and $f^{(j)}(t) = g^{(j)}(t)$ for all $t > 0$. For $j = 0$, $f$ is continuous on $]-\infty, 0[$ and on $]0, \infty[$; at $t = 0$, we have $\lim_{t \to 0^-} f(t) = 0 = f(0)$ and, setting $u := \log t \to -\infty$ and applying~\eqref{eq:gauss-log-limit} with $P \equiv 1$ and $a = 0$,
\[
    \lim_{t \to 0^+} f(t) = \lim_{u \to -\infty} e^{-u^2} = 0 = f(0),
\]
so $f \in C^0(\R)$. Suppose now that the claim holds for some $j \in \N_0$. Then $f^{(j)}$ is differentiable on $]-\infty, 0[$ with $f^{(j+1)}(t) = 0$, and on $]0, \infty[$ with $f^{(j+1)}(t) = g^{(j+1)}(t)$. At $t = 0$, the left-hand derivative of $f^{(j)}$ is $0$, while setting $u := \log h \to -\infty$ and applying~\eqref{eq:log-deriv} and~\eqref{eq:gauss-log-limit} with $P = P_j$ and $a = -(j+1)$ yields the right-hand derivative
\[
    \lim_{h \to 0^+} \frac{f^{(j)}(h) - f^{(j)}(0)}{h}
    = \lim_{h \to 0^+} h^{-(j+1)}\hspace{0.05cm} P_j(\log h) \hspace{0.05cm}e^{-(\log h)^2}
    = \lim_{u \to -\infty} P_j(u) \hspace{0.05cm}e^{-(j+1)u - u^2}
    = 0.
\]
Hence $f^{(j+1)}(0)$ exists and equals $0$. Moreover, $\lim_{t \to 0^-} f^{(j+1)}(t) = 0 = f^{(j+1)}(0)$, and applying~\eqref{eq:gauss-log-limit} with $P = P_{j+1}$ and $a = -(j+1)$ gives
\[
    \lim_{t \to 0^+} f^{(j+1)}(t)
    = \lim_{t \to 0^+} t^{-(j+1)} P_{j+1}(\log t) e^{-(\log t)^2}
    = \lim_{u \to -\infty} P_{j+1}(u) e^{-(j+1)u - u^2}
    = 0 = f^{(j+1)}(0).
\]
Thus $f \in C^{j+1}(\R)$, completing the induction. Consequently, $f \in C^\infty(\R)$. \\

Finally, fix $m, j \in \N_0$. For every $t \ge 1$, we have $1 + |t| = 1 + t \le 2t$, so~\eqref{eq:log-deriv} and the substitution $u := \log t \to +\infty$ give
\[
    (1 + |t|)^m \hspace{0.05cm}|f^{(j)}(t)|
    \le 2^m \hspace{0.03cm}t^{m-j}\hspace{0.04cm} |P_j(\log t)|\hspace{0.05cm}e^{-(\log t)^2}
    = 2^m \hspace{0.03cm}|P_j(u)| \hspace{0.05cm}e^{(m-j)u - u^2}
    \xrightarrow[u \to +\infty]{} 0
\]
by~\eqref{eq:gauss-log-limit} with $P = P_j$ and $a = m - j$. Correspondingly, $\sup_{t \in \R} (1 + |t|)^m |f^{(j)}(t)| < \infty$. Since $m, j \in \N_0$ were arbitrary, $f \in \Sch$.
\end{proof}
Finally, we show that the converse of Corollary~\ref{cor:gh-implies-shad} fails: positive shadowing can occur for composition operators on $\Sch$ without generalized hyperbolicity.  
\begin{example}\label{ex:no-gh}
Consider the non-surjective function $\psi(x) = \sqrt{1 + x^2} + 1$. Note that $\psi'(x) = x\hspace{0.03cm}(1 + x^2)^{-1/2}$ satisfies $|\psi'(x)| < 1$, and an easy induction shows that for every $l \ge 2$ one has $$\psi^{(l)}(x) = Q_l(x)\hspace{0.03cm}(1 + x^2)^{-l + 1/2},$$ where $Q_l$ is a polynomial of degree at most $l - 2$. In particular, $B_l := \sup_{x \in \R} |\psi^{(l)}(x)| < \infty$ for every $l \ge 1$. Together with $\psi(x) > |x| + 1$, this guarantees that $\psi$ satisfies conditions~(i) and~(ii) of~\cite{GJ} and is therefore a symbol for $\Sch$. Moreover, by induction $\psi_n(x) \ge |x| + n$ for all $n \ge 1$ and $x \in \R$. \\

We claim that for every $j \in \N$ there exists $C_j > 0$ such that
\[
    |\psi_n^{(j)}(x)| \le C_j\, n^{j-1} \qquad \text{for all } n \ge 1 \text{ and } x \in \R.
\]

For $j = 1$, since $|\psi'(y)| < 1$ for all $y \in \R$, the chain rule gives
\[
    |\psi_n'(x)| = \prod_{k=0}^{n-1} |\psi'(\psi_k(x))| \le 1 = 1 \cdot n^{1-1}
\]
for all $n \ge 1$ and $x \in \R$, so $C_1 := 1$ works. \\

Fix $j \ge 2$ and assume that for every $1 \le l \le j - 1$ there exists $C_l > 0$ such that $|\psi_n^{(l)}(x)| \le C_l\, n^{l-1}$ for all $n \ge 1$ and $x \in \R$. Applying Fa\`a di Bruno's formula to $\psi_{s+1} = \psi \circ \psi_s$ ($s \ge 1$) and separating the term corresponding to $k = 1$ (that is, $k_j = 1$ and $k_1 = \dots = k_{j-1} = 0$), we obtain
\[
    \psi_{s+1}^{(j)}(x)
    = \psi'(\psi_s(x))\,\psi_s^{(j)}(x)
    + \sum_{k=2}^{j} \psi^{(k)}(\psi_s(x))
    \sum_{\substack{k_1,\dots,k_j \in \N_0 \\ k_1+\dots+k_j = k \\ k_1+2k_2+\dots+jk_j = j}}
    \frac{j!}{k_1!\cdots k_j!} \prod_{l=1}^{j} \left(\frac{\psi_s^{(l)}(x)}{l!}\right)^{k_l}.
\]
For every $(k_1,\dots,k_j) \in \N_0^j$ in the inner sum, subtracting $\sum_{l=1}^{j} k_l = k$ from $\sum_{l=1}^{j} l k_l = j$ gives $\sum_{l=1}^{j} (l-1)k_l = j - k$. Since $k \ge 2$ and every term is non-negative, we have $(l-1)k_l \le j - k \le j - 2$, so $k_j = 0$ and only derivatives of order $1 \le l \le j - 1$ appear. By the induction hypothesis and $s \ge 1$,
\[
    \prod_{l=1}^{j-1} \left|\frac{\psi_s^{(l)}(x)}{l!}\right|^{k_l}
    \le \left(\prod_{l=1}^{j-1} \left(\frac{C_l}{l!}\right)^{k_l}\right) s^{\sum_{l=1}^{j-1} (l-1)k_l}
    = \left(\prod_{l=1}^{j-1} \left(\frac{C_l}{l!}\right)^{k_l}\right) s^{j-k}
    \le \left(\prod_{l=1}^{j-1} \left(\frac{C_l}{l!}\right)^{k_l}\right) s^{j-2}.
\]
Setting
\[
    A_j := \sum_{k=2}^{j} B_k
    \sum_{\substack{k_1,\dots,k_{j-1} \in \N_0 \\ k_1+\dots+k_{j-1} = k \\ k_1+2k_2+\dots+(j-1)k_{j-1} = j}}
    \frac{j!}{k_1!\cdots k_{j-1}!} \prod_{l=1}^{j-1} \left(\frac{C_l}{l!}\right)^{k_l} > 0
\]
(which is independent of $s$ and $x$), and using $|\psi'(\psi_s(x))| \le 1$ together with $|\psi^{(k)}(\psi_s(x))| \le B_k$, we deduce that
\[
    |\psi_{s+1}^{(j)}(x)| \le |\psi_s^{(j)}(x)| + A_j\, s^{j-2} \qquad \text{for all } s \ge 1 \text{ and } x \in \R.
\]
Summing this telescoping inequality over $s = 1, \dots, n-1$ (for $n \ge 2$) and using $|\psi_1^{(j)}(x)| \le B_j$ together with $j - 2 \ge 0$ gives
\[
    |\psi_n^{(j)}(x)|
    \le |\psi_1^{(j)}(x)| + A_j \sum_{s=1}^{n-1} s^{j-2}
    \le B_j + A_j (n - 1)\, n^{j-2}
    \le (B_j + A_j)\, n^{j-1}.
\]
Since the same bound holds trivially for $n = 1$, setting $C_j := B_j + A_j$ completes the induction.\\

Now fix $m \in \N_0$ and let $f \in \Sch$, $n \ge 1$, and $x \in \R$. Clearly,
\[
    |f^{(k)}(\psi_n(x))|
    \le \frac{\|f\|_{2m+2}}{(1 + |\psi_n(x)|)^{2m+2}}
    \le \frac{\|f\|_{2m+2}}{(1 + |x| + n)^{2m+2}}.
\]
Observe also that
\[
    \frac{(1 + |x|)^m}{(1 + |x| + n)^{2m+2}}
    = \frac{1}{(1 + |x| + n)^{m+2}} \left(\frac{1 + |x|}{1 + |x| + n}\right)^m
    \le \frac{1}{n^{m+2}}.
\]
For $j = 0$, setting $D_0 := 1$, we obtain
\begin{equation*}
    \begin{split}
        (1 + |x|)^m\hspace{0.05cm} |(C_\psi^n f)(x)|
    &\le \frac{(1 + |x|)^m}{(1 + |x| + n)^{2m+2}}\, \|f\|_{2m+2}
    \\& \le \frac{D_0}{n^2}\, \|f\|_{2m+2}.
    \end{split}
\end{equation*}

If $m \ge 1$, fix $1 \le j \le m$. For every $1 \le k \le j$ and every $(k_1, \dots, k_j) \in \N_0^j$ such that $\sum_{l=1}^{j} k_l = k$ and $\sum_{l=1}^{j} l k_l = j$, the estimate $|\psi_n^{(l)}(x)| \le C_l\, n^{l-1}$ ($1 \le l \le j$) gives
\begin{align*}
    \prod_{l=1}^{j} \left|\frac{\psi_n^{(l)}(x)}{l!}\right|^{k_l}
    &\le \prod_{l=1}^{j} \left(\frac{C_l}{l!}\, n^{l-1}\right)^{k_l}
     = \left(\prod_{l=1}^{j} \left(\frac{C_l}{l!}\right)^{k_l}\right) n^{\sum_{l=1}^{j} (l-1)k_l} \\
    &= \left(\prod_{l=1}^{j} \left(\frac{C_l}{l!}\right)^{k_l}\right) n^{j-k}
     \le \left(\prod_{l=1}^{j} \left(\frac{C_l}{l!}\right)^{k_l}\right) n^{m},
\end{align*}
since $\sum_{l=1}^{j} (l-1)k_l = j - k< m$. Setting
\[
    D_j := \sum_{k=1}^{j}
    \sum_{\substack{k_1,\dots,k_j \in \N_0 \\ k_1+\dots+k_j = k \\ k_1+2k_2+\dots+jk_j = j}}
    \frac{j!}{k_1!\cdots k_j!} \prod_{l=1}^{j} \left(\frac{C_l}{l!}\right)^{k_l} > 0,
\] Fa\`a di Bruno's formula gives
\begin{align*}
    |(C_\psi^n f)^{(j)}(x)|
    &\le \sum_{k=1}^{j} |f^{(k)}(\psi_n(x))|
    \sum_{\substack{k_1,\dots,k_j \in \N_0 \\ k_1+\dots+k_j = k \\ k_1+2k_2+\dots+jk_j = j}}
    \frac{j!}{k_1!\cdots k_j!} \prod_{l=1}^{j} \left|\frac{\psi_n^{(l)}(x)}{l!}\right|^{k_l} \\
    &\le D_j\, n^m\, \frac{\|f\|_{2m+2}}{(1 + |x| + n)^{2m+2}}.
\end{align*}
Therefore, it holds that
\begin{equation*}
    \begin{split}
        (1 + |x|)^m |(C_\psi^n f)^{(j)}(x)|
    &\le D_j\, n^m\, \frac{(1 + |x|)^m}{(1 + |x| + n)^{2m+2}}\, \|f\|_{2m+2}
    \le \frac{D_j}{n^2}\, \|f\|_{2m+2}.
    \end{split}
\end{equation*}

Letting $C_m' := \max_{0 \le j \le m} D_j > 0$, we conclude that
\[
    \|C_\psi^n f\|_m \le \frac{C_m'}{n^2}\, \|f\|_{2m+2} \qquad \text{for all } n \ge 1 \text{ and } f \in \Sch,
\]
while for $n = 0$ we have $\|C_\psi^0 f\|_m = \|f\|_m \le \|f\|_{2m+2}$. Therefore $C_\psi$ has the positive shadowing property on $\Sch$ by Proposition~\ref{prop:summable}. \\

However, $C_\psi$ is not generalized hyperbolic on $\Sch$. Indeed, let $f \in \Sch \setminus \{0\}$ be the function defined in Lemma~\ref{lem:log-schwartz}, so that $f(x) = e^{-(\log x)^2}$ for all $x > 0$. Since $\psi(x) = \sqrt{1 + x^2} + 1 \le x + 2$ for all $x \ge 0$ and $\psi(0) = 2$, an immediate induction gives $2 \le \psi_n(0) \le 2n$ for all $n \ge 1$. In particular, $\psi_n(0) > 1$ for every $n \ge 1$, and because $x \mapsto e^{-(\log x)^2}$ is decreasing on $[1, \infty[$, it follows that
\[
    \|C_\psi^n f\|_0 \ge f(\psi_n(0)) = e^{-(\log \psi_n(0))^2} \ge e^{-(\log(2n))^2}, \qquad n \ge 1.
\]
Suppose for contradiction that $C_\psi$ is generalized hyperbolic on $\Sch$. By Proposition~\ref{prop:gh}, there exist $r \in \N_0$, $c > 0$, and $t \in ]0, 1[$ such that~\eqref{eq:exp-decay} holds for $m = 0$. Since $f \ne 0$ and $\|\bullet\|_r$ is a norm on $\Sch$, we have $\|f\|_r > 0$, hence
\[
    e^{-(\log(2n))^2} \le \|C_\psi^n f\|_0 \le c\, \|f\|_r\, t^n \qquad \text{for all } n \ge 1.
\] However, as $\log(1/t) > 0$, we have
\[
    \frac{e^{-(\log(2n))^2}}{c\, \|f\|_r\, t^n}
    = \frac{1}{c\, \|f\|_r} \exp\bigl(n \log(1/t) - (\log(2n))^2\bigr)
    \xrightarrow[n\to\infty]{} \infty,
\]
which is a contradiction. Thus $C_\psi$ is not generalized hyperbolic on $\Sch$.
\end{example}

\section{Open questions}\label{sec:open}

We conclude by mentioning two natural questions suggested by our results:
\begin{enumerate}
    \item \emph{Polynomials of odd degree.} If $\psi$ is a polynomial of even degree $d \ge 2$, then $\psi$ is not surjective on $\R$, so any nonempty open interval $W \subset \R \setminus \psi(\R)$ satisfies $\psi_n^{-1}(W) = \emptyset$ for all $n \ge 1$ and $C_\psi$ is not positively topologically expansive on $\Sch$. By contrast, every polynomial of odd degree $d \ge 3$ is surjective, and Example~\ref{ex:chebyshev} shows that $C_\psi$ can be positively topologically expansive. Is $C_\psi$ positively topologically expansive on $\Sch$ for every polynomial $\psi$ of odd degree $d \ge 3$? 
    \item \emph{Characterization of positive shadowing.} There remains a gap between the necessary polynomial escape condition of Theorem~\ref{prop:escape} and the sufficient uniform summability condition of Proposition~\ref{prop:summable}. Is uniform summability necessary for positive shadowing of $C_\psi$ on $\Sch$?
\end{enumerate}

\end{document}